\documentclass[11pt,letterpaper]{amsart}
\usepackage[margin=1in]{geometry}
\usepackage{amssymb,mathtools,microtype}
\usepackage[hidelinks]{hyperref}
\hypersetup{
  pdftitle={Explicit bases for diagonal coinvariants in bounded degree},
  pdfauthor={Camilo Gonz\'alez and Elizabeth Manosalva}
}
\theoremstyle{plain}
\newtheorem{theorem}{Theorem}[section]
\newtheorem{proposition}[theorem]{Proposition}
\newtheorem{lemma}[theorem]{Lemma}
\newtheorem{corollary}[theorem]{Corollary}
\DeclareMathOperator{\Hom}{Hom}
\DeclareMathOperator{\Sym}{Sym}
\DeclareMathOperator{\GL}{GL}
\DeclareMathOperator{\occ}{occ}

\title[Explicit bases for diagonal coinvariants]
  {Explicit bases for diagonal coinvariants\\
   in bounded degree}

\author[C. Gonz\'alez]{Camilo Gonz\'alez}
\address{Departamento de Matem\'atica, Universidad de Concepci\'on,
    Casilla 160-C, 4030000 Concepci\'on, Chile}
\email{\href{mailto:camgonzalezp@udec.cl}{camgonzalezp@udec.cl}}
\author[E. Manosalva]{Elizabeth Manosalva}
\address{Departamento de Matem\'atica, Universidad de Chile, Santiago, Chile}
\email{\href{mailto:elymanosalva.ima@gmail.com}{elymanosalva.ima@gmail.com}}

\date{December 20, 2026}
\thanks{The first author was partially supported by
  ANID--FONDECYT Iniciaci\'on grant No.~11241418.
  The second author was supported by
  ANID--FONDECYT Postdoctorado grant No.~3230329.}

\begin{document}

\begin{abstract}
We construct explicit bases for the diagonal coinvariant ring of the
symmetric group on \(n\) letters acting on any number of alphabets,
in each multidegree of total degree at most \(\lfloor n/2\rfloor+2\).
The bases are adapted to the decomposition into irreducible representations.
For each nontrivial Specht type a projection identifies the first
possible relations with one summand in Pieri's rule. This gives
representatives without row reduction in each multidegree.
In degree \(t+2\) we give two selection rules. For shapes \((t,u,1)\)
we use a spanning tree. For two-row shapes \((t,s)\) with \(s\geq2\)
we select orbit sums by reading the letters of a monomial in order.
\end{abstract}
\maketitle

\section{Introduction}

Artin's basis for the coinvariant ring of \(S_n\) consists of the classes of
the \(n!\) monomials in \(x_1,\ldots,x_n\) for which the exponent of \(x_j\)
is less than \(j\) for every \(j\) \cite{Artin}. What becomes of this rule
when the same permutation acts on several rows of variables?

Let \(S_n\) permute the columns of a \(k\times n\) matrix of commuting
variables over \(\mathbb Q\). We call each row an alphabet. The diagonal
coinvariant ring \(R_{n,k}\) is the quotient of the polynomial ring by the
ideal generated by all homogeneous invariants of positive degree.
Requiring the \emph{total degree} in column \(j\) to be less than \(j\)
still gives a spanning set (Proposition~\ref{prop:tails}).

For two alphabets \(x,y\) and three columns, these bounds give
\(1\cdot3\cdot6=18\) monomials in a space of dimension \(16\)
\cite{Haiman}. Which two can we discard? In the quotient,
\[
 x_2x_3y_3=y_2x_3^2,\qquad x_2y_3^2=y_2x_3y_3.
\]
Deleting the two monomials on the left gives a basis. For each multiset
of three letters we keep the cubic with the largest letter in column two,
taking \(x<y\). This rule works for three columns and any number of
alphabets (Theorem~\ref{thm:three-columns}).

For general \(n\) we organise the representatives by irreducible
representations of \(S_n\). Write \(R_{n,k}[\alpha]\) for the subspace of
degree \(\alpha_c\) in row \(c\) and put \(D=|\alpha|=\sum_c\alpha_c\).
\begin{theorem}\label{thm:main}
Let \(n,k\ge1\) and \(\alpha\in\mathbb N^k\) with \(n\ge 2|\alpha|-4\).
The construction of Sections~\ref{sec:setup}--\ref{sec:two} gives an
explicit basis of \(R_{n,k}[\alpha]\) grouped into bases of individual
copies of Specht modules.
\end{theorem}

For two alphabets, Haiman \cite[Proposition~3.12]{Haiman} proved that
\(\dim R_{n,2}=(n+1)^{n-1}\). Carlsson and Oblomkov
\cite[Theorem~B(b)]{CarlssonOblomkov} constructed a monomial basis
in all degrees. For three alphabets, Haiman \cite[Fact~2.8.1]{Haiman94}
verified the formula
\[
 \dim R_{n,3}=2^{n}(n+1)^{n-2}
\]
for \(n\le5\) and later stated it as a conjecture for general \(n\)
\cite[equation~(2)]{Haiman}. For related bases of Garsia--Haiman
modules of hook shape, see Gillespie \cite{Gillespie}.

Another approach fixes the multidegree and varies \(n\).
Church, Ellenberg and Farb \cite[Problem~1.10]{CEF} asked for the
character of \(R_{n,k}[\alpha]\) for \(k\ge2\), at least for large \(n\).
Ercan \cite[Theorem~12.10]{Ercan} determines it for \(D\geq3\) and
\(n\geq\max\{D,2D-7\}\). He also proves generation of the corresponding
harmonics from the Vandermonde determinant for \(n\geq2D-3\)
\cite[Theorem~14.5]{Ercan}. His proof singles out the shape
\((D-2,D-2,1)\) that also occurs in our hook construction.
We ask how to choose independent polynomial
representatives in the quotient once the multiplicities are known.

For example, in bidegree \((2,2)\) with five columns the representation
of shape \((3,2)\) occurs three times. The four unordered factorisations
of \(x^2y^2\) into two nonconstant monomials give four candidates,
\[
 (x,xy^2),\quad (y,x^2y),\quad (x^2,y^2),\quad (xy,xy).
\]
Any three give a basis of the multiplicity space. In bidegree \((3,2)\)
there are five candidates and only two copies. In
Section~\ref{sec:straightening} we choose two representatives and express the
other three in this basis.

In general, removing the first row of a partition \(\mu\vdash n\)
leaves a diagram whose semistandard fillings by nonconstant monomials
index the candidates. Ercan's presentation and first correction
\cite[Proposition~10.4 and Theorems~10.8--10.9]{Ercan} identify the first possible
degree of relations as \(d_\mu=n+1-\mu_2\) for \(\mu\ne(n)\).
All candidates survive in the stable range \(n\geq2D-1\)
\cite[Corollary~10.11]{Ercan}. The problem is to make the choices
at and beyond \(d_\mu\).

We give two constructions that also apply outside the range of
Theorem~\ref{thm:main}. In degree \(d_\mu\), a projection onto the last
box of the bottom row locates the entire space of relations in one
Pieri summand (Theorem~\ref{thm:pieri}). This yields a basis by taking
linear combinations of fillings. For a single row or a hook with one
box below the row, Theorems~\ref{thm:row} and~\ref{thm:hook} allow us
to keep individual fillings. For \(\mu=(t,s)\), \(t\geq s\geq2\), we
go one degree further. In degree \(t+2\), Theorem~\ref{thm:two}
selects orbit sums according to the first occurrence of each quadratic
divisor. The resulting count (Corollary~\ref{cor:mult}) also follows
from Ercan's resolution. Only the equal-row case is needed for the
proof of Theorem~\ref{thm:main} in Section~\ref{sec:uniform}.

\section{Multisymmetric generators}\label{sec:invariants}
Write \(X_i=(X_{i,1},\ldots,X_{i,k})\) for column \(i\), with
\(\sigma X_{i,c}=X_{\sigma(i),c}\). Put
\[
 P=\mathbb Q[X_{i,c}:1\le i\le n,\ 1\le c\le k],\quad
 I_{n,k}=P\,(P^{S_n})_+,\qquad R_{n,k}=P/I_{n,k}.
\]
Here \(+\) denotes the positive-degree part, \(\deg X_{i,c}=e_c\) and
\(0\in\mathbb N\). Vector inequalities are componentwise.
For a graded space \(W\) write \(W_D\) for its total
degree \(D\) part and \(W[\alpha]\) for its weight space. With
\(X_i^\alpha=\prod_c X_{i,c}^{\alpha_c}\) and \(L_i=\sum_c z_cX_{i,c}\),
the multisymmetric power sums and complete homogeneous polynomials
\cite{Rosas} are given by
\[
 p_\alpha=\sum_i X_i^\alpha,\qquad
 H(z)=\sum_{\alpha\in\mathbb N^k}h_\alpha z^\alpha
     =\prod_{i=1}^n(1-L_i)^{-1}.
\]
\begin{proposition}\label{prop:generators}
For \(1\le d\le n\) the ideals generated by the \(p_\alpha\) and by the
\(h_\alpha\), respectively, with \(1\le |\alpha|\le d\), coincide.
For \(d=n\) both equal \(I_{n,k}\).
\end{proposition}
\begin{proof}
Apply \(\sum_c z_c\partial_{z_c}\) to \(\log H=\sum_i\sum_{j\ge1}L_i^j/j\)
and multiply by \(H\). Comparing coefficients gives
\[
 |\alpha|h_\alpha=\sum_{0<|\beta|,\ \beta\le\alpha}
 \binom{|\beta|}{\beta}p_\beta h_{\alpha-\beta},
 \qquad \binom{|\beta|}{\beta}=\frac{|\beta|!}{\prod_c\beta_c!}.
\]
The term with \(\beta=\alpha\) has a nonzero scalar coefficient, so
induction proves the equality. The power sums through degree \(n\)
generate \(P^{S_n}\) in characteristic zero \cite[Theorem~1]{Vaccarino}.
\end{proof}

\section{Reduction by columns}\label{sec:reduction}
With the notation of Section~\ref{sec:invariants}, we adapt Haiman's
argument for two alphabets
\cite[Lemma~3.2.1 and Corollary~3.2.1]{Haiman94}. Put
\[
 h^{[j]}_\alpha=[z^\alpha]\prod_{i=j}^n(1-L_i)^{-1}
       =[z^\alpha]\left(\prod_{i<j}(1-L_i)\right)H(z).
\]
\begin{proposition}\label{prop:tails}
The polynomials \(h^{[j]}_\alpha\) with \(|\alpha|=j\), \(1\le j\le n\),
generate \(I_{n,k}\). The classes of the monomials
\begin{equation}\label{eq:staircase}
 X_1^{a_1}\cdots X_n^{a_n},\qquad a_j\in\mathbb N^k,\quad |a_j|<j,
\end{equation}
span the quotient, whose top degree is \(\binom n2\).
\end{proposition}
\begin{proof}
The prefix product has degree \(j-1\), so for \(|\alpha|=j\) the
difference \(h^{[j]}_\alpha-h_\alpha\) belongs to the ideal generated
by the \(h_\delta\) with \(0<|\delta|<j\).
Apply Proposition~\ref{prop:generators}. In lexicographic order with
\(X_{1,1}>\cdots>X_{1,k}>X_{2,1}>\cdots>X_{n,k}\), the leading term is
\(\binom j\alpha X_j^\alpha\). Whenever \(|a_j|\ge j\), choose
\(\alpha\le a_j\) of size \(j\) and reduce to smaller monomials.
This terminates in each weight and gives the upper bound
\(\sum_j(j-1)=\binom n2\). For \(k=1\) the leading monomials are pairwise
coprime, giving a Gr\"obner basis. The top monomial
\(\prod_jX_{j,1}^{j-1}\) survives for all \(k\), since setting the other
alphabets to zero splits \(R_{n,1}\to R_{n,k}\).
\end{proof}

For \(n=2\) this gives the basis \(1,X_{2,1},\ldots,X_{2,k}\), since the
only linear relations are the sums in each alphabet. For \(n=3\) put
\(u_a=X_{2,a}\), \(v_a=X_{3,a}\), \(U=\sum_a z_a u_a\), \(V=\sum_a z_a v_a\).
After eliminating the first column, the remaining relations are the
coefficients of \(U^2+UV+V^2\) and \(V^3\).

\begin{theorem}\label{thm:three-columns}
For every \(k\geq1\) a basis of \(R_{3,k}\) is given by the classes of
\[
  1,\quad u_a,\quad v_a,\quad u_a v_b,\quad
  v_a v_b\ (a\le b),\quad v_a v_b u_c\ (a\le b\le c),
\]
where all indices range from \(1\) to \(k\).
\end{theorem}
\begin{proof}
Set \(w_a=u_a+v_a/2\). The defining relations become
\(w_a w_b=-3v_a v_b/4\) and \(v_a v_b v_c=0\).
They eliminate precisely the \(w_aw_b\) in degree two.
In degree three all \(w_aw_bv_c\) vanish. Reducing \(w_aw_bw_c\) in
three ways shows that \(w_av_bv_c\) depends only on the multiset of
indices. For independence, send \(w_av_bv_c\) to \(z_az_bz_c\) and
\(w_aw_bw_c\) to \(-3z_az_bz_c/4\), and send the other cubic monomials
to zero. This linear map kills the cubic generators and all linear
multiples of the quadratics. Distinct multisets have independent images.
Replacing \(w\) by \(u\) is triangular in degree two and leaves the
selected cubics unchanged in the quotient. The top degree is three.
\end{proof}

This gives \(\dim R_{3,k}=1+2k+k^2+\binom{k+1}2+\binom{k+2}3\)
as in \cite{Bergeron}. To compare with Lentfer's dihedral basis
\cite[Theorem~5.2,~(31)]{Lentfer}, take \(I_2(3)\) with no fermionic variables,
reverse the alphabet order and use reflection coordinates
\(A=V\), \(B=2(U+V/2)/\sqrt3\) over \(\mathbb C\). Then
\[
 A^2+B^2=\tfrac43(U^2+UV+V^2),\qquad
 A^3-3AB^2\equiv4V^3\pmod{A^2+B^2}.
\]
His cubic representatives have the greatest letter in the \(B\) factor.
Thus the two bases agree up to a triangular change and rescaling.

For larger \(n\), row reduction of the products \(Mp_\beta\) in a fixed
weight gives a monomial basis. For example, when \(n=5\) and
\(\alpha=(2,2)\), taking all nonzero \(\beta\le\alpha\) and all monomials
\(M\) of weight \(\alpha-\beta\) gives a \(216\times225\) matrix of
rank \(169\) over \(\mathbb Q\). Of the \(64\) candidates in
\eqref{eq:staircase}, only \(56\) are needed. We next choose representatives
uniformly by separating the irreducible representations.

\section{Specht multiplicities and marked columns}\label{sec:setup}
Let \(V=\mathbb Q^k\) have basis \(x_1,\ldots,x_k\), put \(A=\Sym V\)
and identify \(P=A^{\otimes n}\). Write \(\pi:P\to R_{n,k}\) for the
quotient map. For \(\mu=(t,\tau)\vdash n\), call \(\tau\) the \emph{tail}
of \(\mu\) and mark the last \(s=|\tau|=n-t\) columns. We assume \(s>0\).
The trivial representation occurs only in degree zero, since averaging a
representative of an invariant class gives an invariant polynomial.

\subsection{Representatives.}\label{sec:reps}
For a partition \(\rho\), number its boxes in row order. The Young
symmetriser \(c_\rho\) first alternates the tensor positions within each
column of the diagram and then sums over permutations within each row,
without normalisation. Write \(\mathbb S_\rho E=c_\rho(E^{\otimes|\rho|})\)
for the Schur module. We use the semistandard basis and Pieri's rule
as in \cite{Fulton}.

Fill \(\tau\) with monomials in \(A_+\), ordered by degree and then by
increasing lexicographic order of their exponent vectors. Rows increase
weakly and columns strictly. If the product of the entries is \(x^\alpha\),
the filling has weight \(\alpha\). Evaluating the entries in row order
on the marked columns gives a monomial \(m_F\). The vectors
\(B_F=c_\tau m_F\) form a basis of \(\mathbb S_\tau(A_+)\).
For a single row we will also use orbit sums counting each distinct
monomial once.

Let \(T_0\) be the standard tableau of \(\mu\) numbered along rows, and
let \(d_T(j)\) be the column minus the row of \(j\) in \(T\).
The Jucys--Murphy elements \(J_j=\sum_{i<j}(i\,j)\) commute and their
joint content eigenvalues distinguish standard tableaux
\cite{VershikOkounkov}. The seminormal idempotent
\[
 e_T=\prod_{j=1}^n\prod_{\substack{1-j\le u\le j-1\\u\ne d_T(j)}}
               \frac{J_j-u}{d_T(j)-u}
\]
selects the \(T\)-line in each copy of the Specht module \(S^\mu\).
Thus \(M_\mu=e_{T_0}R_{n,k}\) models
\(\Hom_{S_n}(S^\mu,R_{n,k})\). Permutations of the columns and the quotient map commute with
the action of \(\GL(V)\) by linear changes of alphabet.

\begin{lemma}\label{lem:cover}
The map \(\Phi_\mu:\mathbb S_\tau(A_+)\to M_\mu\),
\(B\mapsto\pi(e_{T_0}B)\), is surjective.
The projector \(e_{T_0}\) kills every monomial using fewer than \(s\) columns.
\end{lemma}
\begin{proof}
Write \(e=e_{T_0}\). Work in a fixed weight, so that all modules
are finite dimensional. If a monomial uses fewer than \(s\) columns,
at least \(t+1\) columns are unused. It is fixed by the subgroup
permuting any \(t+1\) of these. By Frobenius reciprocity and Pieri's
rule, an irreducible with such a fixed vector must admit removal of a
horizontal strip of size \(t+1\). This is impossible for \(\mu\), which
has only \(t\) columns. The monomial thus has zero \(\mu\)-isotypic
projection and is killed by \(e\).

Each adjacent transposition within a row of \(T_0\) acts as \(+1\) on
its seminormal line. In particular \(v\in M_\mu\) is fixed by \(S_t\)
on the unmarked columns. Average a polynomial representative of \(v\)
over \(S_t\). Treating the marks as coefficients, the average is a
polynomial in the sums \(\sum_{i\le t}X_i^\beta\), \(\beta\ne0\), by
\cite[Theorem~1]{Vaccarino}. Replace each sum by
\(-\sum_{i>t}X_i^\beta\), since their difference is \(p_\beta\).
This gives a representative on the marks alone. Discard terms missing
a mark to obtain \(B\in A_+^{\otimes s}\). By the first paragraph
\(\pi(eB)=ev=v\).

It remains to put \(B\) in the Young model. Let \(f\) be the seminormal
projector on the marks for the row-numbered tableau of \(\tau\).
As an \(S_s\)-module, \((S^\mu)^{S_t}\) is the sum of the \(S^\rho\)
for which \(\mu/\rho\) is a horizontal strip of size \(t\), each once.
The strip must remove the bottom box in every column, leaving exactly
\(\tau\). In this copy of \(S^\tau\) the row group of \(\tau\) fixes
a unique line by Young's rule, since the Kostka number
\(K_{\tau,\tau}\) is one. Both the \(T_0\)-line and the image of \(f\)
in this copy are that line. Hence \(fe=e\), and \(ef=e\) by taking
adjoints for an invariant inner product.

On any \(S_s\)-module, \(c_\tau\) and \(f\) have the same image.
Indeed the Young symmetriser has rank one on each copy of \(S^\tau\)
and vanishes on other types. Its final row sum puts its image on the
same row-fixed line as \(f\). Thus \(fB\in\mathbb S_\tau(A_+)\) and
\(\Phi_\mu(fB)=\pi(efB)=v\).
\end{proof}

To recover all copies, choose for each standard \(T\) a path from \(T_0\)
to \(T\) by swapping consecutive labels in incomparable boxes. Such paths
exist by connectivity of linear extensions. Let \(U_T\) be the composition
of \(e_{T''}(i\,\,i+1)e_{T'}\) along the steps \(T'\to T''\),
with \(U_{T_0}=1\). Each step is an isomorphism of the corresponding
tableau spaces by Young's seminormal form, since
\(|d_{T'}(i+1)-d_{T'}(i)|>1\). These operators act on the Specht factor
alone. Thus each basis vector of \(M_\mu[\alpha]\) gives, by transport,
a basis of one copy of \(S^\mu\). We use the same notation for any
symmetric group acting on tensor positions.

\subsection{The first degree of relations.}\label{sec:relations}
Put \(K_\mu=\ker\Phi_\mu\) and \(\tau^+=(t+1,\tau_2,\ldots)\).
Ercan's presentation \cite[Theorem~10.3]{Ercan} gives an exact sequence
of graded \(\GL(V)\)-modules
\[
 \mathbb S_{\tau^+}(A_+)\longrightarrow\mathbb S_\tau(A_+)
 \longrightarrow\Hom_{S_n}(S^\mu,R_{n,k})\longrightarrow0.
\]
The second arrow and \(\Phi_\mu\) are surjections from the same
module onto isomorphic targets. In each degree, subtracting the target
character from the source character gives the same kernel character.
By semisimplicity, \(K_\mu\) is thus isomorphic in that degree to the
image of the first arrow. In particular,
\begin{equation}\label{eq:bound}
 \dim K_\mu[\alpha]\le\dim\mathbb S_{\tau^+}(A_+)[\alpha],
 \qquad d_\mu:=|\tau^+|=n+1-\tau_1.
\end{equation}
Below \(d_\mu\) the source vanishes. At \(D=d_\mu\) every entry of the
source is linear. The injectivity in \cite[Theorems~10.7 and~10.8]{Ercan}
therefore gives
\begin{equation}\label{eq:first-kernel}
 (K_\mu)_{d_\mu}\cong\mathbb S_{\tau^+}V .
\end{equation}
The arguments below can also be read using only the presentation.
In degree \(d_\mu\) it shows that the kernel is either zero or isomorphic
to \(\mathbb S_{\tau^+}V\), since this module is irreducible when nonzero.
The explicit relations in Sections~\ref{sec:first-boundary-bases}
and~\ref{sec:pieri} attain the corresponding upper bounds.

\subsection{Polarised relations.}\label{sec:polar}
For \(b_j\in A_+\) set \(L_i=\sum_j z_j b_j(X_i)\) on every column.
All positive powers of \(u\) in \(\prod_i(1-uL_i)\) have invariant
coefficients of positive degree in the variables. In the quotient,
\[
 \prod_{i\le t}(1-uL_i)=\prod_{i>t}(1-uL_i)^{-1},
 \qquad h_{t+1}(L_{t+1},\ldots,L_n)=0,
\]
by taking the coefficient of \(u^{t+1}\), where \(h_{t+1}\) is the ordinary
complete homogeneous polynomial. See also \cite[Theorem~2.1]{Ercan}.

Henceforth \(X_1,\ldots,X_s\) locally denote the marks.
Let \(\occ_s\) retain only terms using every mark. If \(g\) is a coefficient
of the vanishing polynomial above and \(M\) is a polynomial on the marks,
then \(\pi(e_{T_0}\occ_s(Mg))=0\) by Lemma~\ref{lem:cover}. We apply
\(\occ_s\) after multiplication, since \(M\) may supply a missing mark.
To omit \(b\) fillings when \(\dim K_\mu[\alpha]\le b\), it suffices to
exhibit \(b\) relations in the Young model with an invertible minor on
those coordinates. Projection onto the omitted coordinates then
identifies the kernel with \(\mathbb Q^b\).

\section{Elimination for row and hook tails}\label{sec:first-boundary-bases}
Assume \(D=d_\mu\). By~\eqref{eq:bound}, \(D-(t+1)=s-\tau_1\), the number of boxes below the first row of \(\tau\). We treat zero and one such box. To choose individual letters of a weight we use the order \(x_1<\cdots<x_k\). The entries of a filling are always sorted in the monomial order of Section~\ref{sec:setup}.

For \(n=5\), \(\mu=(3,2)\) and weight \(x^2y^2\), write \(B_{f,g}\) for the sum of distinct monomials with entries \(f,g\) on the two marks. The fully occupied part of \([z_x^2z_y^2]h_4(z\cdot X_1,z\cdot X_2)\) is
\[
 3B_{x,xy^2}+3B_{y,x^2y}+B_{x^2,y^2}+4B_{xy,xy}.
\]
The last coefficient is \(2\cdot2\), one binomial coefficient from each mark. By~\eqref{eq:first-kernel} this vector spans the kernel, so any one of the four coordinates can be eliminated.

\begin{theorem}[A single row]\label{thm:row}
Let \(D>s\geq1\), \(\tau=(s)\) and \(n=D+s-1\). In each weight \(\alpha\) of size \(D\), omit any one filling of \(\tau\). The images under \(\Phi_\mu\) of the remaining \(B_F\) form a basis of \(M_\mu[\alpha]\).
\end{theorem}
\begin{proof}
Here \(t+1=D\) and \(\tau^+=(D)\). The weight space of \(\Sym^D V\) is one-dimensional. The relation
\(\occ_s([z^\alpha]h_D(z\cdot X_1,\ldots,z\cdot X_s))\)
has a positive coordinate at every filling. In the distinct orbit
sums this coordinate is the product of the multinomial coefficients of
its entries. In the basis \(B_F\) one divides by \(\prod_f m_f!\), where
\(m_f\) is the multiplicity of the entry \(f\) in \(F\).
The assertion follows from~\eqref{eq:bound}.
\end{proof}

For a definite choice, combine the first \(D-s+1\) letters of \(\alpha\) into one entry and leave the others linear. For a hook some coefficients may vanish, and the choice requires more care.

\begin{theorem}[A hook tail]
\label{thm:hook}
Let \(D>s\geq2\), \(\tau=(s-1,1)\), \(n=D+s-2\), and \(r=D-s+1\). Let \(\alpha\) have total degree \(D\), and let \(a=|\operatorname{supp}\alpha|\). If \(a=1\), retain every semistandard filling. If \(a>1\), form the following list of \(a\) vectors on \(\operatorname{supp}\alpha\).
\begin{enumerate}
\item Choose \(q_0\), with \(0\leq q_0\leq\alpha\) and \(|q_0|=r\), by filling the capacities \(\alpha_i\) greedily in the fixed variable order.
\item Draw an edge \(i\to j\) whenever \(i\neq j\), \((q_0)_i>0\), and \((q_0)_j<\alpha_j\). Scan these directed edges lexicographically, retaining an edge if it joins distinct components of the underlying undirected forest. Append \(q_0+e_j-e_i\) for each retained edge.
\item Choose the least leaf \(v\) of the tree for which \((q_0)_v\) is either \(0\) or \(\alpha_v\). Remove from the list the point corresponding to its incident edge, keeping \(q_0\).
\end{enumerate}
For each of the \(a-1\) remaining vectors \(q\), omit the filling \(F(q)\) with \(x^q\) in the bottom box and the residual \(s-1\) linear entries sorted across the top. The remaining classes \(\Phi_\mu(B_F)\) form a basis of \(M_\mu[\alpha]\).
\end{theorem}

\begin{proof}
Here \(\tau^+=(D-1,1)\). In weight \(\alpha\), the left side of
\(\Sym^{D-1}V\otimes V\cong\Sym^D V\oplus\mathbb S_{(D-1,1)}V\)
has dimension \(a\), one choice for the last letter. The first summand
has dimension one. Thus \eqref{eq:bound} gives
\(\dim K_\mu[\alpha]\le a-1\), which settles \(a=1\).

\emph{Relations.}
Let \(b=s\) denote the bottom mark. For each \(c\in\operatorname{supp}\alpha\), put
\[
 R_c=\occ_s\!\left([z^{\alpha-e_c}]
 h_{D-1}(z\cdot X_1,\ldots,z\cdot X_s)
 \left(\sum_{i\ne b}X_{i,c}-(s-1)X_{b,c}\right)\right).
\]
To see that \(R_c\) belongs to the Young model, apply \(c_\tau\) to
\(X_{1,c}\). The column alternation gives \(X_{1,c}-X_{b,c}\).
Summing over the top row gives exactly \((s-2)!\) times the linear
factor above. Both multiplication by the symmetric factor and
\(\occ_s\) commute with \(c_\tau\), so \(R_c\in\mathbb S_\tau(A_+)\).
As \(D-1=t+1\), Section~\ref{sec:polar} gives \(R_c\in K_\mu[\alpha]\).

\emph{Coordinates.}
Fix \(q\le\alpha\) of size \(r\). Since \(r\ge2\), the bottom
entry of \(F(q)\) is strictly larger than every linear entry.
In \(B_{F(q)}\) only the identity column permutation keeps this entry
at the bottom. Row permutations fixing the resulting monomial
number \(\prod_i(\alpha_i-q_i)!\). No other semistandard filling can
contribute to \(m_{F(q)}\). It would have the same multiset of entries
with \(x^q\) at the right end of the top row. For \(s=2\) this violates
column strictness, and for \(s>2\) the column alternation cannot move
that entry to the bottom.

There are \(\alpha_c-q_c\) possible top marks for the linear factor
in \(R_c\). Each leaves a coefficient \(\binom rq\) at the bottom.
Choosing the bottom mark instead contributes
\(-(s-1)\binom{r-1}{q-e_c}\). Using
\(\binom{r-1}{q-e_c}=(q_c/r)\binom rq\), zero when \(q_c=0\), and
dividing by the row stabiliser gives
\begin{equation}\label{eq:hook-first-defect-pivot}
 [B_{F(q)}]R_c=
 \frac{\binom rq}{\prod_i(\alpha_i-q_i)!}
    \left(\alpha_c-\frac{D}{r}q_c\right).
\end{equation}

\emph{Independence.}
The sets of possible sources \(\{i:(q_0)_i>0\}\) and targets
\(\{j:(q_0)_j<\alpha_j\}\) are nonempty since \(0<r<D\).
They cover the support. Choose an edge between distinct vertices,
possible since \(a>1\). Every other vertex is adjacent to one of its
endpoints, so the graph is connected. The scan therefore yields a tree.
Its \(a-1\) edge vectors \(e_j-e_i\) are independent, as is seen by
successively inspecting and removing a leaf. Hence the \(a\) listed
points are affinely independent.

The greedy choice leaves at most one coordinate strictly between its
bounds. Since the tree has at least two leaves, one satisfies the last
step. Once its edge is removed, the remaining points all have coordinate
\((q_0)_v\) at this leaf, different from \((c_*)_v\) for
\(c_*=(r/D)\alpha\). In a linear relation among the \(q-c_*\), that
coordinate forces the coefficients to sum to zero, and affine
independence forces them all to vanish. By
\eqref{eq:hook-first-defect-pivot}, the rows of the omitted coordinates
are nonzero multiples of these vectors. Their rank is \(a-1\), so
projection onto the omitted coordinates identifies the entire kernel
with \(\mathbb Q^{a-1}\), as required.
\end{proof}

\paragraph{Example.}
Take \(D=n=4\), \(\tau=(1,1)\), and weight \(x^2yz\), with \(x<y<z\)
for the greedy choice. Here \(r=3\) and \(q_0=x^2y\).
The edges \(x\to z\) and \(y\to z\) give \(xyz\) and \(x^2z\).
The leaf \(x\) removes \(xyz\) from the list. Thus we omit the columns
\((z,x^2y)\) and \((y,x^2z)\), with coordinate rows
\((-2,-1,3)\) and \((-2,3,-1)\) on \(R_x,R_y,R_z\).
In the order on monomials of Section~\ref{sec:setup} the retained columns
are \((x,xyz)\), \((yz,x^2)\) and \((xz,xy)\), giving nine vectors in
the \((2,1,1)\)-isotypic component.

\section{A Pieri construction for arbitrary tails}\label{sec:pieri}
We now give a uniform complement to the relations at \(D=d_\mu\).
The construction can involve linear combinations of fillings.
In the notation of Section~\ref{sec:setup} set
\[
 h=\ell(\tau),\qquad \lambda=\tau-e_h,\qquad
 r=D-s+1=t+2-\tau_1\ge2,\qquad W=\mathbb S_\tau(A_+)_{D}.
\]
Thus \(\lambda\) is obtained by deleting the last box of the bottom row,
suppressing any zero part.
Let \(p\) extract the part of degrees \((1,\ldots,1,r)\) on the \(s\)
marks, in row order. Its image on \(W\) will be
\[
 Y=\mathbb S_\lambda V\otimes\Sym^r V
   =\bigoplus_{\substack{\nu/\lambda\ \text{horizontal}\\
                  |\nu/\lambda|=r}} Y_\nu,
 \qquad Y_\nu\cong\mathbb S_\nu V,
\]
by Pieri's rule, omitting zero summands. We regard \(Y\) as a subspace of
\(A_+^{\otimes s}\), with the degree-\(r\) factor last. Let
\(H_\lambda\) be the product of the hook lengths of \(\lambda\), with
\(H_\varnothing=1\), and set \(L(y)=c_\tau y/H_\lambda\).

\begin{theorem}\label{thm:pieri}
Let \(|\alpha|=D=d_\mu\). Then \(p:(K_\mu)_D\to Y_{\tau^+}\) is an
isomorphism, with both spaces zero for \(k<h\). Apply \(\Phi_\mu\)
to the following weight-\(\alpha\) vectors to obtain a basis of \(M_\mu[\alpha]\).
\begin{enumerate}
\item Take all \(B_F\) except those with a degree-\(r\) entry in the
last box and linear entries elsewhere.
\item For each \(\nu\ne\tau^+\), lift the basis of \(Y_\nu[\alpha]\)
in Section~\ref{sec:pieribasis} by \(L\).
\end{enumerate}
\end{theorem}
\begin{proof}
\emph{The projection and its section.}
Permuting marks preserves the multiset of their degrees. Thus a
filling contributing to \(p\) must have one degree-\(r\) entry and
\(s-1\) linear entries. The unique largest entry lies in a corner.
If that corner is above the bottom row, its column ends above that
row. Column alternation followed by row symmetrisation cannot bring
the entry to the last mark. If the corner is the last box, both
permutations must fix it for a term to survive. The two stabilisers
are precisely the column and row groups of \(\lambda\). Hence, deleting
the last entry \(x^q\) to obtain \(G\), we have \(p(B_F)=(c_\lambda m_G)\otimes x^q\).
Conversely every semistandard linear filling \(G\) of \(\lambda\) and
every degree-\(r\) monomial give such an \(F\) by appending the monomial.
The nonzero images therefore form a basis of \(Y\), and the first
family in the statement is a basis of \(\ker p\). For \(y\in Y\) the
same stabilisers give
\(p(c_\tau y)=(c_\lambda\otimes 1)y=H_\lambda y\), since
\(c_\lambda^2=H_\lambda c_\lambda\). Thus \(pL=1_Y\), including
\(\lambda=\varnothing\).

\emph{The projected relations.}
Suppose \(k\ge h\). Put \(1\) at each mark in the first row of \(\tau\)
and the letter \(x_i\) at each mark of row \(i\ge2\), obtaining a
monomial \(M\). With \(g=h_{t+1}(X_{1,1},\ldots,X_{s,1})\), set
\[
 Z=\occ_s(c_\tau(Mg))=c_\tau\occ_s(Mg).
\]
This lies in \(W\), since \(\deg M+\deg g=s-\tau_1+t+1=D\).
The factor \(g\) vanishes in the quotient by Section~\ref{sec:polar},
and the ideal is stable under permutations of the marks.
By Lemma~\ref{lem:cover}, \(e_{T_0}\) kills the discarded terms. Hence \(Z\in(K_\mu)_D\).

To see that \(p(Z)\ne0\), put \(x_i\) at each mark of row \(i\)
and multiply the entry at the last mark by \(x_1^{r-1}\). This monomial has the
required degrees. Since \(g\) supplies only \(x_1\)'s, each letter
of \(M\) below the first row must stay in its row. This forces the
identity column permutation. For each row permutation the preimage
requires a unique term of \(g\), of degree
\(\tau_1+r-1=t+1\) and coefficient one. Thus the coefficient is
\(\prod_i\tau_i!\), also when \(h=1\).

By Section~\ref{sec:relations}, \((K_\mu)_D\) is isomorphic to a
quotient of \(\mathbb S_{\tau^+}V\). Since \(Z\ne0\) and the latter
module is irreducible, this recovers \eqref{eq:first-kernel}.
Projection onto prescribed degrees commutes with \(\GL(V)\).
The restriction of \(p\) is therefore injective by irreducibility.
The strip \(\tau^+/\lambda\) contains the deleted box and
\(r-1\) boxes in columns strictly to the right of \(\tau\).
It is horizontal, so multiplicity one identifies the image with
\(Y_{\tau^+}\). If \(k<h\), the source in the presentation and
\(Y_{\tau^+}\) both vanish in this degree.

\emph{The complement.}
For \(w\in W\) write \(p(w)=y_++y'\), where \(y_+\in Y_{\tau^+}\)
and \(y'\) belongs to the sum of the other summands. There is a unique
\(z\in(K_\mu)_D\) with \(p(z)=y_+\). Then \(w-z-L(y')\in\ker p\).
Applying \(p\) also proves uniqueness, giving
\[
 W=(K_\mu)_D\oplus\ker p\oplus
       L\left(\bigoplus_{\nu\ne\tau^+}Y_\nu\right).
\]
Taking weight \(\alpha\) and applying \(\Phi_\mu\) proves the claim.
\end{proof}

\subsection{An explicit basis of each Pieri summand.}\label{sec:pieribasis}
Identify \(\Sym^r V\) with the symmetric tensors by averaging. In
\(V^{\otimes D}\), start with the semistandard vectors \(c_\nu m_F\)
of shape \(\nu\) filled by letters of weight \(\alpha\).
Choose a standard tableau \(R\) of shape \(\nu\) extending the
row-numbered tableau of \(\lambda\), for instance by numbering the
added boxes in row order. Apply the transport \(U_R\) of Section~\ref{sec:reps} for \(S_D\) and average the
last \(r\) tensor positions. Multiply those \(r\) factors to return
to the marked-column model of \(Y\).

Under Schur--Weyl duality the starting vectors are a basis of
the row-numbered line tensored with \(\mathbb S_\nu V[\alpha]\).
The transport replaces this line by the \(R\)-line. In \(S^\nu\) the
projector for the row-numbered tableau of \(\lambda\) on the first
\(s-1\) positions selects precisely the span of the lines of its
standard extensions, by the branching rule. This span contains
a unique \(S_r\)-fixed line by Pieri's rule. The projector commutes
with the average, and its image in the first \(s-1\) tensor factors
is \(c_\lambda(V^{\otimes(s-1)})\) by the row-fixed-line argument in
Lemma~\ref{lem:cover}.
Use Young's orthogonal form over \(\mathbb R\). If a vector on the
fixed line has zero coordinate at one extension, invariance forces
zero at every neighbour, since each allowed adjacent swap has
nonzero off-diagonal coefficient. Such swaps connect all linear
extensions of the strip. A nonzero fixed vector thus has nonzero
coordinate at \(R\). Averaging is orthogonal projection onto that
fixed line, so it is nonzero on the \(R\)-line.
It identifies that line with the fixed line and acts trivially on the
Schur factor. This proves the prescription over \(\mathbb Q\), since
the projectors, transports and average are rational.

\paragraph{Example.}
Take \(n=6\), \(D=5\), \(k\ge5\) and the multilinear weight \(1^5\).
The tails \((2,2)\) and \((2,1,1)\) both give \(\lambda=(2,1)\) and
\(r=2\). The shapes \((4,1),(3,2),(3,1,1),(2,2,1)\) in \(Y\)
have weight dimensions \(4,5,6,5\), respectively, by the hook-length
formula. For \(\mu=(2,2,2)\) we omit \((3,2)\) and \(\ker p=0\), leaving
\(15\) vectors. For \(\mu=(2,2,1,1)\) we omit \((3,1,1)\).
There are \(\binom52=10\) additional fillings in \(\ker p\), obtained by
placing the quadratic in the upper right box and sorting the remaining
letters in the first column. This gives \(10+14=24\) vectors.

\section{Two-row partitions one degree later}\label{sec:two}
Let \(\mu=(t,s)\), \(t\ge s\ge2\), \(n=t+s\) and
\(D=t+2=d_\mu+1\). For \(s=1\) the multiplicity would be zero,
since on one mark the coefficients of \((z\cdot X_1)^{t+1}\) kill all
monomials of degree at least \(t+1\). Put \(a=D-s\ge2\).
For a weight \(\alpha\) of size \(D\), a \emph{profile} is a partition
of the multiset of letters of \(x^\alpha\) into \(s\) nonempty unordered
blocks. Denote the set of profiles by \(\mathcal P_{\alpha,s}\).
For \(\rho\in\mathcal P_{\alpha,s}\), let \(u_\rho\) be the sum of the
distinct monomials assigning its blocks to the \(s\) marks. These form
a basis of \(\Sym^s(A_+)[\alpha]\).

Write the occurrences in increasing order as \(b_1,\ldots,b_D\).
Identify each monomial with its exponent vector. Put
\[
 Q_j=\{b_i b_l:1\le i<l\le j\},\qquad
 Q_D=\{q\le\alpha:|q|=2\}.
\]
We specify the profiles to omit by their nonsingleton blocks alone.
All unused letters of the full weight are singletons.

\paragraph{Initial step.}
Let \(\beta\) be the weight of the first \(a+2\) occurrences.
For \(a>2\) omit the profile \(q\mid(\beta-q)\) for each
\(q\in Q_{a+2}\), with block sizes \(2\) and \(a\). These sizes distinguish
the blocks. For \(a=2\) use Table~\ref{tab:pairs}. If only one letter
is repeated in the initial four, call it \(x\) and name the others in
increasing order. Otherwise name all letters in increasing order.

\begin{table}[ht]
\centering
\caption{Initial omissions for \(a=2\) and absolute determinants
after the row scalings in the proof of Theorem~\ref{thm:two}.}\label{tab:pairs}
\(\begin{array}{c|l|c}
\text{Letters}&\text{Nonsingleton blocks}& |\det|\\ \hline
xxxx & xx\mid xx & 2\\
xxxy & xx\mid xy,\quad xxx & 3\\
xxyy & xx\mid yy,\quad xy\mid xy,\quad xxy & 2\\
xxyz & xx\mid yz,\quad xy\mid xz,\quad xxy,\quad xxz & 4\\
xyzw & xy\mid zw,\quad xz\mid yw,\quad xw\mid yz,\quad
       xyz,\quad xyw,\quad xzw & 4
\end{array}\)
\end{table}

\paragraph{Later steps.}
For \(j=a+3,\ldots,D\), and each \(q\in Q_j\setminus Q_{j-1}\),
choose the least \(i<j\) with \(b_i b_j=q\). Use the first \(a\)
occurrences among \(b_1,\ldots,b_{j-1}\) other than occurrence \(i\)
as a second block \(u\). Omit the profile \(q\mid u\).
Make the choice independently for each new quadratic.

For instance, for \(\mu=(4,4)\) in weight \(x^3y^3\) the initial letters
\(xxxy\) give the omissions \(xx\mid xy\) and \(xxx\).
The fifth letter introduces \(yy\), so we omit \(xx\mid yy\).
The last letter adds nothing. The retained profiles are
\[
 xxy,\quad xyy,\quad yyy,\quad xy\mid xy,\quad xy\mid yy.
\]

\begin{theorem}\label{thm:two}
For \(\mu=(t,s)\), \(t\ge s\ge2\), and \(|\alpha|=t+2\), the
vectors \(\Phi_\mu(u_\rho)\) indexed by the retained profiles form
a basis of \(M_\mu[\alpha]\). Their transports under the \(U_T\)
form a basis of the \(\mu\)-isotypic component of \(R_{n,k}[\alpha]\).
\end{theorem}
\begin{proof}
Here \(\tau=(s)\) and \(\tau^+=(t+1)\). A filling of \(t+1\) boxes
in degree \(t+2\) has one quadratic and \(t\) linear entries. The
quadratic determines the remaining letters in weight \(\alpha\), so
\eqref{eq:bound} gives \(\dim K_\mu[\alpha]\le|Q_D|\). For each
\(q\in Q_D\) define
\[
 R_q=\occ_s\bigl([w z^{\alpha-q}]\,
 h_{t+1}(z\cdot X_1+wX_1^q,\ldots,z\cdot X_s+wX_s^q)\bigr).
\]
These are symmetric in the marks and belong to \(K_\mu[\alpha]\)
by Section~\ref{sec:polar}. Write \(B_{\rho,q}=[u_\rho]R_q\).

Order the blocks of \(\rho\) arbitrarily as \(\gamma_1,\ldots,\gamma_s\),
put \(r_i=|\gamma_i|\), and use
\(\gamma!=\prod_c\gamma_c!\),
\(\binom{\gamma}{q}=\prod_c\binom{\gamma_c}{q_c}\).
Since the orbit sum counts each monomial once, it suffices to take the
coefficient of \(\prod_i X_i^{\gamma_i}\). Choosing \(wX_i^q\) at mark
\(i\) requires \(q\le\gamma_i\) and gives the contribution
\[
 (r_i-1)\frac{(r_i-2)!}{(\gamma_i-q)!}
           \prod_{j\ne i}\frac{r_j!}{\gamma_j!}.
\]
Indeed the quadratic input occupies one of \(r_i-1\) positions there.
Summing and removing nonzero row and column factors gives
\begin{equation}\label{eq:normal}
 N_{\rho,q}:=\frac{B_{\rho,q}}{q!\prod_i(r_i!/\gamma_i!)}
      =\sum_{i=1}^s\frac{1}{r_i}\binom{\gamma_i}{q}.
\end{equation}

\emph{Unequal rows.}
For \(a>2\) the initial submatrix of \(N\), indexed by \(q,u\in Q_{a+2}\),
is
\begin{equation}\label{eq:initial}
 A_{q,u}=\tfrac12\delta_{q,u}+\frac{1}{a}\binom{\beta-q}{u}.
\end{equation}
To show that it is invertible, label the \(a+2\) occurrences separately.
Given \(v\in\ker A\), put \(y_{ij}=y_{ji}=v_{b_i b_j}\) for \(i\ne j\),
\(S=\sum_{i<j}y_{ij}\) and \(d_i=\sum_{j\ne i}y_{ij}\), all on these
initial occurrences. For \(q=b_i b_j\), the binomial coefficient in
\eqref{eq:initial} counts pairs of type \(u\) disjoint from
\(\{i,j\}\), even when letters coincide. Thus
\[
 0=\tfrac a2 y_{ij}+S-d_i-d_j+y_{ij}.
\]
Summing over unordered pairs gives \((a/2+\binom a2)S=0\).
With \(S=0\), summing over \(j\ne i\) gives \((a-2)d_i=0\).
Hence all \(d_i\) vanish and the displayed equations force \(v=0\).

\emph{Equal rows.}
For \(a=2\) the last argument fails. The only possible nonsingleton
blocks are two quadratics or one cubic. Multiply their respective rows
in \(N\) by \(2\) or \(3\). With \(e_q\) the coordinate vector at \(q\),
the scaled rows are
\[
 u\mid v\longmapsto e_u+e_v,\qquad
 c\longmapsto\sum_{q\le c,\ |q|=2}\binom cq e_q.
\]
In particular \(u\mid u\) gives \(2e_u\). For \(xxyz\), with columns
\(xx,xy,xz,yz\), the initial matrix is
\[
 \begin{pmatrix}
 1&0&0&1\\ 0&1&1&0\\ 1&2&0&0\\ 1&0&2&0
 \end{pmatrix}.
\]
Direct expansion gives the five absolute determinants in
Table~\ref{tab:pairs}. Each initial matrix is therefore invertible.

\emph{Subsequent blocks.}
Every \(q\in Q_j\setminus Q_{j-1}\) must use occurrence \(j\).
There are \(j-2\ge a\) earlier occurrences left after choosing its
partner. All quadratic divisors of the second block belong to
\(Q_{j-1}\). Thus \(q\) is the only new quadratic divisor visible in
this row, and distinct choices give distinct profiles. All earlier
rows vanish on the new columns. By \eqref{eq:normal}, before the
extra row scalings the chosen submatrix of \(N\) is block lower
triangular with subsequent diagonal blocks \(\tfrac12 I\).
Its order is \(|Q_D|\), so the relations attain the upper bound and
the retained orbit sums project to a basis.
\end{proof}

\begin{corollary}\label{cor:mult}
Under the hypotheses of Theorem~\ref{thm:two}, with
\(\ell=|\operatorname{supp}\alpha|\), the multiplicity of \(S^{(t,s)}\)
in \(R_{n,k}[\alpha]\) is
\[
 |\mathcal P_{\alpha,s}|-\binom{\ell}{2}-\#\{i:\alpha_i\ge2\}.
\]
For \(k\ge D\) and a multilinear weight \(1^D\) this is
\(\left\{\begin{smallmatrix}D\\s\end{smallmatrix}\right\}-\binom D2\),
where the braces denote a Stirling number of the second kind.
\end{corollary}
\begin{proof}
The rule omits one profile per feasible quadratic, either a pair of
distinct letters or a square. In multilinear weight the profiles are
set partitions into \(s\) blocks.
\end{proof}

For \(t=s=D-2\) the multilinear formula becomes
\(\binom D3+3\binom D4-\binom D2\), by choosing a triple or two pairs.
The multiplicity also follows from Ercan's complex
\cite[Theorem~10.5 and equation~(10.4)]{Ercan}. For \((t,s)\) its term in
homological degree two starts at \(n+2>D\). In total degree \(D\) the
term in homological degree one is \(\Sym^t V\otimes\Sym^2 V\).
Its constituents have second part at most two by Pieri. Since
\(D\le n\), the first homology vanishes by \cite[Theorem~11.7]{Ercan}.
The differential is therefore injective in this degree and subtracts
one dimension per feasible quadratic in weight \(\alpha\).

\subsection{Reduction in the selected basis.}\label{sec:straightening}
Let \(O,H\) index the omitted and retained profiles. For a vector with
coordinate column \(v\) in the orbit sums, solve \(B_O z=v_O\) in
order of first occurrence. Subtracting the corresponding combination
of the \(R_q\) gives the coordinates \(v_H-B_H z\) on the retained sums.
This uses the original coefficients \(B\) and hence needs no change of
basis to account for the scalings in \eqref{eq:normal}.

For unequal rows the initial system even has a direct inverse.
To pass to \(N\), divide the right-hand side by
\(\prod_i(r_i!/\gamma_i!)\) in row \(\rho\), and use unknowns
\(y_q=q!z_q\). Let \(A y=f\) be the resulting initial system, with
\(A\) as in \eqref{eq:initial}. Write \(f_{ij}=f_{b_i b_j}\) and
\(y_{ij}=y_{b_i b_j}\) for pairs of initial occurrences. Put
\(T=\sum_{i<j} f_{ij}\), \(T_i=\sum_{j\ne i} f_{ij}\).
Using \(S,d_i\) for the pair sums of the unknowns as in the proof,
the same two summations now give
\[
 S=\frac{2T}{a},\quad
 d_i=\frac{2((a-1)S-aT_i)}{a-2},\quad
 y_{ij}=\frac{2(a f_{ij}-S+d_i+d_j)}{a+2}.
\]
Permuting equal letters leaves these formulas unchanged, so
\(y_{ij}\) depends only on the type of the pair. Every subsequent
unknown is twice the residual in its row of \(N\).

\paragraph{Example.}
For \(\mu=(3,2)\) in weight \(x^3y^2\) write \([f,g]=\Phi_\mu(u_{\{f,g\}})\).
The rule retains \(P_1=[x,x^2y^2]\) and \(P_2=[y,x^3y]\).
With columns \(x^2,xy,y^2\), the relation matrices and reductions are
\[
 B_O=\begin{pmatrix}3&2&2\\4&7&0\\2&0&1\end{pmatrix},\qquad
 B_H=\begin{pmatrix}3&6&3\\6&3&0\end{pmatrix},\qquad
 \begin{aligned}
 [x^2,xy^2]&=-3P_1+2P_2,\\
 {}[xy,x^2y]&=-P_2,\\
 {}[y^2,x^3]&=3P_1-4P_2 .
 \end{aligned}
\]
Here the rows of \(B_O\) follow the order of the three left-hand sides.
The determinant of \(B_O\) is \(-15\).
In degree four a single deletion sufficed for the same Specht type
in weight \(x^2y^2\).

\subsection{The uniform range.}\label{sec:uniform}
\begin{proof}[Proof of Theorem~\ref{thm:main}]
The hypothesis is equivalent to \(D\le \lfloor n/2\rfloor+2\).
Use \(1\) in degree zero. In positive degree consider each
\(\mu=(t,\tau)\vdash n\) with \(1\le s=|\tau|\le D\).
These suffice by Lemma~\ref{lem:cover} since each marked column
requires positive degree. Put \(m=\lfloor n/2\rfloor\). As
\(\mu_2\le m\), we have
\[
 d_\mu=n+1-\mu_2\ge \lceil n/2\rceil+1,\qquad D\le m+2 .
\]
If \(D<d_\mu\), take every \(B_F\) of weight \(\alpha\).
If \(D=d_\mu\), use Theorem~\ref{thm:pieri}, or either rule of
Section~\ref{sec:first-boundary-bases} when applicable.
If \(D>d_\mu\), necessarily \(n=2m\), \(D=m+2\) and \(\mu_2=m\),
so \(\mu=(m,m)\). Theorem~\ref{thm:two} applies for \(m\ge2\).
For \(m=1\) the degree exceeds the top degree in Proposition~\ref{prop:tails}.
Applying \(\Phi_\mu\) and the transports of Section~\ref{sec:reps}
to the chosen representatives completes the proof.
\end{proof}

For \(D\ge4\) and \(n\ge2D-3\), one can use individual fillings
throughout. Indeed a relation requires \(\mu_2\ge n+1-D\).
For \(n=2D-2\) this forces \(\mu=(D-1,D-1)\).
For \(n=2D-3\) the only possibilities are
\((D-1,D-2)\) and \((D-2,D-2,1)\), covered by
Theorems~\ref{thm:row} and~\ref{thm:hook}. At \(n=2D-4\)
the additional tails with two boxes below their first row are
\((D-3,1,1)\) and, for \(D\ge5\), \((D-3,2)\). We use Theorem~\ref{thm:pieri} for precisely these cases.

For example, in the bidegree \((2,2)\) of the introduction with \(n=5\),
the multiplicities in the order
\((4,1),(3,2),(3,1,1),(2,2,1),(2,1,1,1)\)
are \(1,3,3,3,1\). The row and hook rules each omit one filling,
for \((3,2)\) and \((2,2,1)\) respectively. This recovers the dimension
\(4+15+18+15+4=56\) of Section~\ref{sec:reduction}.

\section*{Declaration of AI assistance}
We used OpenAI's \href{https://chatgpt.com}{ChatGPT}, including the
GPT-6-based Codex assistant, to explore examples,
write and check code, develop proofs and revise the text. Suggestions
included the change of variables in Theorem~\ref{thm:three-columns},
the projection and lift in Theorem~\ref{thm:pieri}, and the ordering
of quadratics and the disjoint-pair argument in Theorem~\ref{thm:two}.
The authors take responsibility for the mathematical content.

\end{document}